\documentclass[11pt]{article}
\usepackage[a4paper,margin=28mm]{geometry}
\usepackage[T1]{fontenc}
\usepackage{lmodern,microtype}
\usepackage{amsmath,amssymb,amsthm,mathtools}
\usepackage{xcolor}
\usepackage{aliascnt}
\usepackage[hidelinks]{hyperref}
\usepackage{cleveref}
\usepackage{mathrsfs}
\usepackage{enumitem}

\setlist{itemsep=3pt,topsep=5pt}
\allowdisplaybreaks[2]

\newtheorem{theorem}{Theorem}
\newaliascnt{proposition}{theorem}

\aliascntresetthe{proposition}
\newaliascnt{lemma}{theorem}
\newtheorem{lemma}[lemma]{Lemma}
\aliascntresetthe{lemma}
\newaliascnt{corollary}{theorem}

\aliascntresetthe{corollary}
\newtheorem*{degree-theorem}{\Cref{thm:degree}}
\theoremstyle{remark}
\newaliascnt{remark}{theorem}

\aliascntresetthe{remark}
\theoremstyle{definition}
\newtheorem{question}{Question}
\crefname{theorem}{theorem}{theorems}
\Crefname{theorem}{Theorem}{Theorems}
\crefname{proposition}{proposition}{propositions}
\Crefname{proposition}{Proposition}{Propositions}
\crefname{lemma}{lemma}{lemmas}
\Crefname{lemma}{Lemma}{Lemmas}
\crefname{corollary}{corollary}{corollaries}
\Crefname{corollary}{Corollary}{Corollaries}
\crefname{remark}{remark}{remarks}
\Crefname{remark}{Remark}{Remarks}
\crefname{question}{question}{questions}
\Crefname{question}{Question}{Questions}

\newcommand{\N}{\mathbb N}
\newcommand{\F}{\mathbb F}
\newcommand{\C}{\mathbb C}

\newcommand{\Fc}{\mathcal{F}}
\newcommand{\Pc}{\mathcal{P}}
\newcommand{\SL}[1]{\operatorname{SL}(\F_{#1}^2)}
\newcommand{\PSL}[1]{\operatorname{PSL}(\F_{#1}^2)}
\newcommand{\Cay}{\operatorname{Cay}}
\newcommand{\girth}{\operatorname{girth}}
\newcommand{\tr}{\operatorname{tr}}

\newcommand{\GL}{\operatorname{GL}}

\newcommand{\one}{\mathord{{1}\mkern-7mu{1}}}
\newcommand{\shortbar}{\rule{0.5pt}{4pt}}

\title{Minimal Cayley graphs with vanishing independence ratio and large girth\thanks{The first, third and fifth authors were supported by the Alexander von Humboldt Foundation in the framework of the Alexander von Humboldt Professorship of Daniel Kr{\'a}l' endowed by the Federal Ministry of Education and Research.
The second author was supported by a Polish Ministry of Education and Science grant (Per\l{}y Nauki; PN/01/0265/2022).
The research of the fourth author was supported by the National Science Centre, Poland, under grant no.\ 2022/47/B/ST6/02837 within the OPUS 24 program.
}}

\author{
Igor Balla\thanks{Institute of Mathematics, Leipzig University, Augustusplatz 10, 04109 Leipzig, Germany. E-mail: {\tt iballa1990@gmail.com, bartlomiej.kielak@uni-leipzig.de}}\and
J\k{e}drzej Hodor\thanks{Theoretical Computer Science Department, Faculty of Mathematics and Computer Science and Doctoral School of Exact and Natural Sciences, Jagiellonian University, Krak\'ow, Poland. E-mail: {\tt jedrzej.hodor@gmail.com}}\and
Bart\l{}omiej Kielak\footnotemark[2]\and
Krzysztof Kosiorowski\thanks{Theoretical Computer Science Department,
Faculty of Mathematics and Computer Science,
Jagiellonian University, Krak\'ow, Poland. E-mail: {\tt krzysztof.m.kosiorowski@gmail.com}}\and
Daniel Kr\'al'\thanks{Institute of Mathematics, Leipzig University, Augustusplatz 10, 04109 Leipzig, and Max Planck Institute for Mathematics in the Sciences, Inselstra{\ss}e 22, 04103 Leipzig, Germany. E-mail: {\tt dan.kral@mis.mpg.de}}
}

\date{}

\begin{document}

\maketitle

\begin{abstract}
A Cayley graph is called minimal if it is connected but removing any generator yields a disconnected graph. 
In the 1990s, Babai conjectured that for any $\varepsilon > 0$, there exists a minimal Cayley graph on $n$ vertices 
with independence number at most $\varepsilon n$. We present a construction of such graphs, which in addition have large girth.
We use a semidirect product arising from the action of $\SL{q}$ on $\F_q^2$ to construct, for infinitely many $d$, 
a minimal Cayley graph of degree $d$ whose eigenvalues are all greater than $-4d^{7/8}$. 
To obtain large girth, we combine this construction with a Ramanujan Cayley graph of large girth.

The original construction of such graphs,
which was based on the semidirect product arising from the action of $\GL(\F_2^r)$ on $\F_2^r$,
was produced by ChatGPT-6 Astra.
We streamlined the produced construction,
which led to an improvement of its spectral properties and
a more accessible presentation.
\end{abstract}

\section{Introduction}

Cayley graphs appear in many contexts in mathematics,
particularly in additive combinatorics, coding theory and geometric group theory, and
in theoretical computer science due to their symmetries and expansion properties.
Formally, for a finite group $G$ with identity $1_G$ and
a set $S\subseteq G\setminus\{1_G\}$,
the \emph{Cayley graph} $\Cay(G,S)$ is the simple undirected graph with
\[
V(\Cay(G,S))=G,\qquad
E(\Cay(G,S))=\bigl\{\{x,xs\}:x\in G,\ s\in S \bigr\}.
\]
Note that the graph $\Cay(G,S)$ is connected iff the set $S$ is generating.
We say that the graph $\Cay(G,S)$ is \emph{minimal}
if $S$ is a minimal generating set of $G$,
i.e.~$S$ is generating but no proper subset of it generates $G$.

In 1978, Babai~\cite{Bab78} asked
whether minimal Cayley graphs have bounded chromatic number.
Subsequently, Babai~\cite{Bab95} conjectured that
the answer is negative and
there exist minimal Cayley graphs with arbitrarily small independence ratio.
Babai~\cite{Bab78}, together with the result of Malle, Saxl, and Weigel~\cite{MSW94}, showed that for every finite group $G$,
there exists a generating set $S$ such that the graph $\Cay(G,S)$ is $3$-colorable, see also \cite[Theorem 2.2]{GarK25}.
The first example of a minimal Cayley graph with chromatic number $4$
was constructed by Garc\'ia-Marco and Knauer \cite{GarK25} (we remark that
all minimal Cayley graphs on up to 511 vertices are $4$-colorable~\cite{EvaKP25}),
who also showed that $\Cay(G,S)$ is $3$-colorable for any minimal generating set $S$
if $G$ is nilpotent, Dedekind, or generalized dihedral.

Davies, Hatzel and Yepremyan~\cite{DavHY26}
have recently answered Babai's question concerning the chromatic number in the negative
by constructing minimal Cayley graphs that have arbitrarily large chromatic number;
they also conjectured the existence of minimal Cayley
graphs with both the chromatic number and girth being arbitrarily large.

In this paper, we prove both the conjecture of Babai
on the existence of minimal Cayley graphs with arbitrarily small independence ratio, and
the conjecture of Davies, Hatzel and Yepremyan
on the existence of minimal Cayley graphs with arbitrarily large chromatic number and girth.

\begin{theorem}\label{thm:main}
For infinitely many integers $n$,
there exist a group $G$ of order $n$ and a minimal generating set $S$ such that the graph $\Gamma=\Cay(G,S)$ satisfies
\[
\frac{\alpha(\Gamma)}{n}\le
4\left(\frac{\log\log n}{\log n}\right)^{1/8}
\qquad\text{and}\qquad
\girth(\Gamma)\ge\frac{\log n}{2\log\log n}\;.
\]
\end{theorem}

\noindent As in the statement of Theorem~\ref{thm:main}, throughout this paper
we use $\alpha(\Gamma)$ and $\girth(\Gamma)$ to denote the \emph{independence number} and \emph{girth} of a graph $\Gamma$ (we refer to Section~\ref{sec:prelim} for graph theory notions not yet defined).

The crucial property of the graph constructed to prove Theorem~\ref{thm:main} is that
its smallest eigenvalue $\lambda_{\min}$ is sufficiently small in absolute value;
the desired bound on the independence number then follows from Hoffman's bound, which relates a graph's independence ratio with its spectral properties.
In particular, we obtain the following while proving Theorem~\ref{thm:main}.
Note that Theorem~\ref{thm:degree} and Hoffman's bound directly yield the existence of minimal Cayley graphs with vanishing independence ratios.

\begin{theorem}
\label{thm:degree}
For infinitely many $d \in \N$,
there exists a minimal Cayley graph of degree $d$ such that
the smallest eigenvalue $\lambda_{\min}$ of its adjacency matrix satisfies
\[
\lambda_{\min}>-4d^{7/8}.
\]
\end{theorem}

Theorem~\ref{thm:degree} raises the question of how small $|\lambda_{\min}|$ can be for a minimal Cayley graph of degree $d$, which we discuss in the concluding section.
In particular, an Alon--Boppana-type argument implies (see \Cref{prop:ramanujan-lower}) that
\[
\lambda_{\min} \le -2\sqrt{d-1} + O(d^{1/6}).
\]
If this bound were asymptotically tight,
then the corresponding minimal Cayley graphs
would have arbitrarily small independence ratio with a better dependence on their degree.

\subsection{Overview of the proof of \texorpdfstring{\Cref{thm:main}}{Theorem 1}}

The proof of \Cref{thm:main} has two parts.
We first obtain a minimal Cayley graph whose smallest eigenvalue
is small in absolute value by considering a semidirect product of $(\F_q^2)^\Omega$ with $\SL{q}$,
where $\Omega$ is a sufficiently large index set.
For each $\omega \in \Omega$,
we identify a particular group element $s_\omega$
which is $0$ in all coordinates of $(\F_q^2)^\Omega$ except for $\omega$.
Since deleting any element forces the corresponding coordinate to remain zero,
this immediately implies the minimality of the set $S = \{s_\omega : \omega\in\Omega \}$.
We then show that conjugation produces every value in each coordinate,
which implies that $S$ is a generating set.
To bound $\lambda_{\min}$,
we decompose the adjacency matrix according to the characters of $(\F_q^2)^\Omega$.
On each resulting subspace,
we bound the smallest eigenvalue using a lower bound on the dimension of a nontrivial representation of $\SL{q}$,
together with a second-moment estimate for characters. This establishes Theorem~\ref{thm:degree}.

To obtain a minimal Cayley graph which also has large girth,
we consider the product of the group described above with $\PSL{r}$ for a sufficiently large prime power $r$, and
we pair the aforementioned generators with elements of a generating set for a Ramanujan Cayley graph on $\PSL{r}$,
following the construction of Morgenstern\footnote{Note that we could have equally well used the celebrated construction of 
Ramanujan Cayley graphs due to Lubotzky, Phillips, and Sarnak~\cite{LubPS88}, but chose not to for convenience.}~\cite{Mor94}.
The minimality of the resulting generators will be inherited from the minimality of the generators of the first group,
while large girth will be inherited from the large girth of the Ramanujan Cayley graph. 

We then estimate the spectrum of the adjacency matrix of the resulting Cayley graph.
On the subspace of functions which are constant in the second coordinate,
we note that our matrix behaves equivalently to that of the Cayley graph of the former group,
so that all of the corresponding eigenvalues are the same as before (we refer to them as the \emph{old} eigenvalues).
On the other hand, for the orthogonal complement of this subspace,
every eigenspace is a nontrivial representation of $\PSL{r}$.
Using a lower bound on the dimension of a nontrivial representation of $\PSL{r}$,
together with an even-power trace estimate,
we show that all of the corresponding \emph{new} eigenvalues are small in absolute value.
As a result, we conclude that the graph is connected,
i.e.~ the graph is defined by a generating set, and
we again obtain a bound on the smallest eigenvalue. Finally, we apply Hoffman's bound in order to conclude that our construction has a vanishing independence ratio, so that together with the aforementioned large girth property, we conclude that our construction verifies Theorem~\ref{thm:main}.

\section{Preliminaries}
\label{sec:prelim}

In this section, we fix notation used throughout the paper and
recall results that we employ in our arguments.
We start with graph theory notation.
All graphs considered in this paper are undirected and simple, i.e.~without loops or parallel edges.
If $\Gamma$ is a graph, we write $V(\Gamma)$ for the vertex set of $\Gamma$.
The \emph{girth} of a graph $\Gamma$, denoted by $\girth(\Gamma)$, is the length of the shortest cycle of $\Gamma$ (or $\infty$ if $\Gamma$ is acyclic).
A subset of vertices of a graph $\Gamma$ is \emph{independent} if no two are adjacent,
the \emph{independence number} of a graph $\Gamma$, denoted by $\alpha(\Gamma)$, is the size of the largest independent set, and
the \emph{independence ratio} is $\alpha(\Gamma)/|V(\Gamma)|$.
A graph $\Gamma$ is \emph{$k$-colorable} if there exists a partition of its vertex set $V(\Gamma)$ into at most $k$ independent sets and its \emph{chromatic number}, denoted by $\chi(\Gamma)$, is the smallest $k$ such that $\Gamma$ is $k$-colorable.
The \emph{adjacency matrix} of a graph $\Gamma$
is the matrix $A\in\{0,1\}^{V(\Gamma)\times V(\Gamma)}$ such that
$A(u,v)=1$ iff $uv$ is an edge of $\Gamma$. Moreover, when we refer to the eigenvalues of $\Gamma$, we will always mean the eigenvalues of $A$ viewed as a matrix over $\C$.

We next fix linear algebra notation.
For a finite set $X$,
let $\ell^2(X)$ be the space of functions $f:X\to\C$ with inner product $\langle f,h\rangle=\sum_{x\in X}\overline{f(x)}h(x)$.
For a subset $S\subseteq X$, $\one_{S}:X\to\{0,1\}$ denotes the indicator function of $S$,
i.e.~the function equal to one on $S$ and zero on $X\setminus S$;
if $S=X$, we simply write $\one$, i.e.~$\one$ is the constant function with value $1$ on $X$.
In the following, we will identify a linear operator $A : \ell^2(X) \rightarrow \ell^2(Y)$ with
the corresponding matrix $A \in \C^{Y \times X}$ via the equation $A(y,x) = (A \one_{\{x\}})(y)$.
We write $A^*$ for the adjoint of an operator $A$ and when $A$ is self-adjoint (and so its eigenvalues are real),
we write $\lambda_1(A)$, $\lambda_2(A)$ and $\lambda_{\min}(A)$
for the largest, second largest and smallest eigenvalue of $A$, respectively.
For matrices $A,B\in\C^{X\times X}$, we define the \emph{Frobenius inner product} and the \emph{Frobenius norm} by
\[
\langle A,B\rangle_F
=\sum_{x,y\in X}\overline{A(x,y)}B(x,y),
\quad\mbox{and}\quad
\|A\|_F = \sqrt{\langle A,A\rangle_F}.
\]

We next introduce notation related to group theory.
Let $G$ be a finite group.
The identity element of $G$ is denoted by $1_G$.
For a subset $S\subseteq G$, $\langle S \rangle$ denotes the subgroup generated by $S$, i.e.~ the smallest subgroup of $G$ that contains $S$. If $\langle S \rangle  = G$ then we say that $S$ is a \emph{generating set} of $G$. We also write $S^{-1} = \{ s^{-1} : s \in S \}$ for the set of inverses of the elements in $S$.
For an element $s\in G$,
we define the \emph{right translation} and the \emph{left translation}
$R_s,L_s:\ell^2(G)\to\ell^2(G)$ by $(R_sf)(x)=f(xs)$ and $(L_sf)(x)=f(s^{-1}x)$, respectively.
We note that the adjacency matrix of $\Cay(G,S)$ is the linear operator $A:\ell^2(G)\to\ell^2(G)$ given by 
\[
A=\sum_{s\in S\cup S^{-1}}R_s.
\]

For a finite abelian group $H$, a \emph{character} of $H$ is a group homomorphism $\chi:H\to S^1$, where $S^1=\{z\in\C:|z|=1\}$, and we denote the Pontryagin dual group consisting of all characters of $H$ by $\widehat{H}$.
Note that $\one\in\widehat{H}$ is the identity element of $\widehat{H}$ and is referred to as the \emph{trivial character};
other elements of $\widehat{H}$ are referred to as \emph{nontrivial characters}.
It is well-known that the characters form an orthogonal basis of $\ell^2(H)$.
In particular, for every nontrivial $\chi\in\widehat{H}$, we have $\sum_{x\in H}\chi(x) = 0$.

Given a vector space $V$,
$\GL(V)$ denotes the \emph{general linear group} on $V$, i.e.~ the group of invertible linear operators $B : V \rightarrow V$.
For a finite field $\F_q$ of order $q$, 
the \emph{special linear group} of $\F_q^2$ and the \emph{projective special linear group} of $\F_q^2$
are $\SL{q} = \{B \in \GL(\F_q^2) : \det(B) = 1\}$ and $\PSL{q} = \SL{q} / \{I, -I\}$, respectively,
where $I$ denotes the identity matrix.
Given a group $G$ and a vector space $V$ over $\C$,
a \emph{representation} of $G$ is a group homomorphism $\rho : G \rightarrow \GL(V)$ and
the \emph{dimension} of $\rho$ is $\dim(V)$.
The representation $\rho$ is \emph{nontrivial} if $\rho(G) \neq \{I\}$.

In our argument, we need the following standard result from representation theory,
which goes back to the character calculations of Frobenius~\cite{Fro96}, Schur~\cite{Sch07} and Jordan~\cite{Jor07};
an elementary proof follows from \cite[Lemma 1.3.3]{Tao15}, also see~\cite[Exercise 1.3.10]{Tao15}.

\begin{lemma}
\label{lem:dimension}
For every prime power $q$,
any nontrivial representation of $\SL{q}$ or $\PSL{q}$ has dimension at least $(q-1)/2$.
\end{lemma}

Another standard result needed in our argument is Hoffman's bound~\cite[Formula (3)]{Hae78},
which provides an upper bound on the independence ratio of a graph in terms of the ratio of its smallest eigenvalue to its degree.

\begin{lemma}\label{lem:ratio}
Let $\Gamma$ be a $d$-regular graph on $n$ vertices, where $d>0$, and let $A$ be its adjacency matrix. Then
\[
\frac{\alpha(\Gamma)}{n} \le\frac{-\lambda_{\min}(A)}{d-\lambda_{\min}(A)}.
\]
\end{lemma}

\iffalse
\begin{proof}
Let $W\subseteq V(\Gamma)$ be a nonempty independent set and
set $f=n\one_{W}-|W|\one\in\ell^2(V(\Gamma))$.
Note that
\begin{align*}
\langle f,f\rangle & =(n-|W|)|W|^2+|W|(n-|W|)^2=n|W|(n-|W|)&\mbox{and}\\
\langle f,Af\rangle &= n^2\langle\one_{W},A\one_{W}\rangle-n|W|\langle\one_W,A\one\rangle-n|W|\langle\one,A\one_W\rangle+|W|^2\langle\one,A\one\rangle\\
 & = n^2\cdot 0-n|W|d|W|-n|W|d|W|+|W|^2dn=-dn|W|^2.
\end{align*}
Hence, we obtain that
\[
-dn|W|^2=\langle f,Af\rangle
\ge\lambda_{\min}(A)\langle f,f\rangle
=\lambda_{\min}(A)n|W|(n-|W|),
\]
which can be rearranged after dividing by $n|W|$ to
\[-\lambda_{\min}(A)n\ge (d-\lambda_{\min}(A))|W|.\]
This inequality yields the statement of the lemma as the choice of $W$ was arbitrary.
\end{proof}
\fi

Finally, we remark that all logarithms in this paper are assumed to have base $2$.

\section{Minimal Cayley graphs with smallest eigenvalue of lower order than degree}
\label{sec:base}

This section is devoted to proving Theorem~\ref{thm:degree},
which we restate for convenience.

\begin{degree-theorem}
For infinitely many $d \in \N$,
there exists a minimal Cayley graph of degree $d$ such that
the smallest eigenvalue $\lambda_{\min}$ of its adjacency matrix satisfies
\[
\lambda_{\min}>-4d^{7/8}.
\]
\end{degree-theorem}

We now present the group $G$ along with a generating set $S$ and
establish the desired properties of the Cayley graph $\Cay(G,S)$ in the rest of the section.
Fix $q$ to be an odd prime power and set
\[
P=\left\{\begin{pmatrix}1\\a\end{pmatrix}:a\in\F_q\right\}\quad\mbox{and}\quad
\Omega=P\times(\SL{q}\setminus\{-I\}).
\]
We define $H=(\F_q^2)^\Omega$ and consider the diagonal action of $\SL{q}$ on $H$, i.e.~ we let $\SL{q}$ act coordinatewise on $H$, so that $(Bx)(u,C)=Bx(u,C)$ for all $B\in\SL{q}$, $x\in H$ and $(u,C)\in\Omega$.
We define $G$ to be the semidirect product $H \rtimes \SL{q}$ given by
\[
(x,B) * (y,C)=(x+By,BC)
\]
for all $(x,B),(y,C)\in G$.
Note that the identity element of $G$ is $(0,I)$ and
the inverse element of $(x,B)$ is $(x,B)^{-1}=(-B^{-1}x,B^{-1})$.

We next define the generating set $S$.
For $(u,C) \in \Omega$,
we write $\one_{(u,C)}$ for the indicator $\one_{\{(u,C)\}}\in\{0,1\}^\Omega$ of the singleton $\{(u,C)\}$, and
set
\[
s_{u,C}=(u\one_{(u,C)},C).
\]
In other words, $s_{u,C}$ is the element of $G$ such that
all the coordinates of its $H$ part are equal to $(0,0)$ except for the coordinate indexed by $(u,C)$ which is equal to $u$, and
the $\SL{q}$ part of $s_{u,C}$ is equal to $C$.
Finally, set $S=\{s_{u,C}:(u,C)\in\Omega\}$.
Note that $|\SL{q}| = q^3 - q$ and so
\[|S|=|P|\,(|\SL{q}|-1)=q^4-q^2-q.\]

As a first step towards proving Theorem~\ref{thm:degree},
we establish that $S$ is a~minimal generating set of $G$ without involutions. The proof is split into the following lemmas.

\begin{lemma}
\label{lem:generating}
$S$ is a generating set of $G$.
\end{lemma}

\begin{proof}
The definition of $S$ yields that the projection of $\langle S\rangle$ onto $\SL{q}$,
i.e.~ $\{B : (x,B) \in \langle S \rangle \text{ for some }x\in H\}$,
contains every matrix in $\SL{q}$ except possibly $-I$.
As $\begin{psmallmatrix}0&-1\\1&0\end{psmallmatrix}^2=-I$,
the projection in fact contains all matrices in $\SL{q}$.
Thus, for every $E\in\SL{q}$, there exists $z_E\in H$ such that $(z_E,E)\in\langle S\rangle$.
Consider any $(y,I)\in\langle S \rangle$ and observe that
\begin{align*}
(z_E,E) * (y,I) * (z_E,E)^{-1} & = (z_E,E) * (y,I) * (-E^{-1}z_E,E^{-1}) \\
                               & = (z_E+Ey-EE^{-1}z_E, EIE^{-1})=(Ey,I).
\end{align*}			       
It follows that for all $E\in\SL{q}$,
\begin{equation}
\label{eq:conjugation}
(Ey,I)\in\langle S\rangle \text{ whenever } (y,I)\in\langle S \rangle.
\end{equation}

We next show that $(v \one_{(u,C)}, I) \in \langle S \rangle$ for every $v \in \F_q^2$ and $(u,C)\in\Omega$.
Fix $v \in \F_q^2$ and $(u,C)\in\Omega$.
If $v=0$, then $(v \one_{(u,C)}, I)=(0, I)\in \langle S \rangle$ as $(0, I)$ is the identity element of $G$.
Hence, we assume that $v\neq 0$ for the rest of the paragraph.
Let $w$ be any vector in $P$ that is linearly independent of $u$ and
set $x=u\one_{(u,C)}-w\one_{(w,C)}\in H$.
Observe that
\[s_{u,C} * s_{w,C}^{-1}=(u\one_{(u,C)},C)*(-C^{-1}w\one_{(w,C)},C^{-1})=(x,I),\]
which implies that $(x,I)$ is contained in $\langle S \rangle$.
Consider the matrix $B = \begin{psmallmatrix} \shortbar & \shortbar \\ u + w & w \\ \shortbar & \shortbar \end{psmallmatrix} \begin{psmallmatrix} \shortbar & \shortbar \\ u & w \\ \shortbar & \shortbar \end{psmallmatrix}^{-1} $;
here we use the notation $\begin{psmallmatrix} \shortbar & \shortbar \\ u & w \\ \shortbar & \shortbar \end{psmallmatrix}$ for the matrix with two columns, the first being $u$ and the second being $w$.
Since $\begin{psmallmatrix} \shortbar & \shortbar \\ u & w \\ \shortbar & \shortbar \end{psmallmatrix}$ and $\begin{psmallmatrix} \shortbar & \shortbar \\ u + w & w \\ \shortbar & \shortbar \end{psmallmatrix}$
have the same determinant, it follows that the determinant of $B$ is one and so $B \in \SL{q}$.
Observe that
\[Bx - x=(Bu-u)\one_{(u,C)}-(Bw-w)\one_{(w,C)}=w\one_{(u,C)}.\]
Since $(x,I)$ is contained in $\langle S \rangle$,
the element $(Bx,I)$ is also contained in $\langle S \rangle$ by \eqref{eq:conjugation}, and
so the element
\[(Bx, I) * (x,I)^{-1}=(Bx - x, I)=(w \one_{(u,C)}, I)\]
is also contained in $\langle S \rangle$.
As $v\neq 0$, there exists $D \in \SL{q}$ such that $Dw = v$ and
so \eqref{eq:conjugation} yields that $(Dw \one_{(u,C)}, I)=(v \one_{(u, C)}, I)$ is contained in $\langle S \rangle$, as desired.

We next show that $(x,I)\in\langle S\rangle$ for every $x\in H$.
Consider $x\in H$ and note that
\[x=\sum_{(u,C) \in \Omega}x(u,C)\one_{(u,C)}.\]
Since $(x(u,C)\one_{(u,C)},I)$ is contained in $\langle S \rangle$ for every $(u,C) \in \Omega$ and
the product of these elements in $G$ is $(x,I)$,
the element $(x,I)$ is contained in $\langle S\rangle$.

Consider now an arbitrary element $(x,C)$ of the group $G$.
Recall that $z_C\in H$ was chosen so that $(z_C,C)\in\langle S\rangle$.
Since the element $(x-z_C,I)$ is contained in $\langle S\rangle$,
we obtain that $(x-z_C,I)*(z_C,C)=(x,C)$ is also contained in $\langle S\rangle$.
As the choice of the element $(x,C)$ was arbitrary, we conclude that $S$ is a generating set.
\end{proof}

\begin{lemma}
\label{lem:minimal-generating}
$S$ is a minimal generating set of $G$.
\end{lemma}

\begin{proof}
By Lemma~\ref{lem:generating}, $S$ is a generating set.
Consider $s_{u,C}\in S$ and
observe that any element of $\langle S \setminus \{ s_{u,C} \}\rangle$
has the coordinate of its $H$ part which is indexed by $(u,C)$ being equal to $0$.
In particular, $S \setminus \{ s_{u,C} \}$ is not a generating set of $G$.
\end{proof}

\begin{lemma}
\label{lem:no-involutions}
The set $S$ has no involutions.
\end{lemma}

\begin{proof}
Suppose for the sake of contradiction that there exists $s_{u,C} \in S$ such that $s_{u,C}^2 = (0,I)$.
Note that $s_{u,C}^2 = ((u + Cu)\one_{(u,C)}, C^2)$.
The Cayley-Hamilton Theorem yields that
\[ C^2 - (\tr C) C + (\det C) I =0,\]
which, using $C^2=I$ and $\det C=1$, implies that $(\tr C) C=2I$.
Since $q$ is an odd prime power, the matrix $2I$ is nonzero and so $C$ is a scalar multiple of $I$.
Finally, we obtain using $u+Cu=0$ that $C=-I$,
which is not possible by the definition of $\Omega$.
\end{proof}

We can now proceed with the core lemma of the section,
which gives the desired lower bound on the smallest eigenvalue of the adjacency matrix of $\Cay(G,S)$.

\begin{lemma}
\label{lem:lambda-min}
The degree of the graph $\Cay(G,S)$ is $2|S|$ and the smallest eigenvalue of its adjacency matrix $A$ satisfies
\[
\lambda_{\min}(A)
\ge-6q^{7/2}.
\]
\end{lemma}

\begin{proof}
Since a minimal generating set cannot contain two distinct elements which are inverses of each other, \Cref{lem:minimal-generating} and \Cref{lem:no-involutions} imply that $S \cap S^{-1} = \emptyset$, so that $\Cay(G,S)$ is $2|S|$-regular and $A=\sum_{s \in S}(R_s + R_{s^{-1}})$.

Now let $M = \sum_{s \in S}R_s$ and note that $A=M + M^*$ (as $R_s^* = R_s^{-1}$).
For every character $\chi \in \widehat{H}$ of $H$,
we define the linear map $\Phi_\chi:\ell^2(\SL{q})\to\ell^2(G)$ as
\[
\Phi_\chi(f)(x,B)=\chi(x)f(B)
\]
where $f \in \ell^2(\SL{q})$ and $(x,B) \in G$.
Since $H$ is abelian,
the characters in $\widehat{H}$ form an orthogonal basis of $\ell^2(H)$ and
therefore the images $\{ \Phi_\chi(\ell^2(\SL{q})) : \chi \in \widehat{H} \}$ are mutually orthogonal and
sum to $\ell^2(G)$.
We will show that each of these images is invariant under $A$;
it will then suffice to study the action of $A$ on each image separately.

Fix a character $\chi \in \widehat{H}$ for the remainder of the proof.
For $(u,C)\in\Omega$, we define $\chi_{u,C}:\F_q^2 \to\{z\in\C:|z|=1\}$ by
\[
\chi_{u,C}(w)=\chi(w\one_{(u,C)})
\]
where $w \in \F_q^2$.
Note that $\chi_{u,C}$ is a character of $\F_q^2$ (it is the restriction of the character $\chi$ to the coordinate indexed by $(u,C)$).
Observe that for all $f \in \ell^2(\SL{q})$ and $(x,B) \in G$,
we have
\begin{align*}
(M\Phi_{\chi}(f))(x, B)
= \sum_{(u,C) \in \Omega} (R_{s_{u,C}} \Phi_{\chi}(f))(x, B)
&= \sum_{(u,C) \in \Omega} \Phi_{\chi}(f) ( (x,B) * s_{u,C} )\\
&= \sum_{(u,C) \in \Omega} \Phi_{\chi}(f) (x + Bu \one_{(u,C)}, BC)\\
&= \sum_{(u,C) \in \Omega} \chi(x + Bu \one_{(u,C)}) f(BC)\\
&= \chi(x) \sum_{(u,C) \in \Omega} \chi_{u,C}(Bu) f(BC).
\end{align*}
Now define the matrix $T \in \C^{\SL{q} \times \SL{q}}$ by
\[
T(B, BC) = 
\begin{cases}
\sum_{u \in P} \chi_{u,C}(Bu) &\text{if } C \neq -I\\
0 &\text{if } C = -I,
\end{cases}
\]
where $B, C \in \SL{q}$, and observe that the above computation may equivalently be expressed as $M \Phi_{\chi} = \Phi_{\chi} T$.
An analogous calculation yields $M^* \Phi_{\chi} = \Phi_{\chi} T^*$.
It follows that $A\Phi_\chi=\Phi_\chi(T +T^*)$ and
so the image $\Phi_{\chi}(\ell^2(\SL{q}))$ is invariant under $A$.
Moreover, since the map $\Phi_\chi$ is injective,
the eigenvalues of $A$ restricted to this image are exactly the same as the eigenvalues of $T + T^*$. Therefore, it will suffice to bound the smallest eigenvalue of $T+ T^*$.

To this end, we decompose $T$ into two parts according to whether the corresponding characters are trivial or nontrivial.
Define $k:\SL{q}\rightarrow\{0,\ldots,q\}$ by
\[
k(C)=
\begin{cases}
|\{u\in P:\chi_{u,C}=\one\}|,& C\ne-I,\\
0,& C=-I.
\end{cases}
\]
Thus, for $C\ne-I$, $k(C)$ counts the trivial coordinate characters indexed by $(u,C)$.
Define $K,E\in\C^{\SL{q}\times\SL{q}}$ by
\[
K(B,BC)=k(C)
\quad\text{and}\quad
E(B,BC)=
\begin{cases}
\displaystyle\sum_{\substack{u\in P\\\chi_{u,C}\ne\one}}\chi_{u,C}(Bu),& C\ne-I,\\
0,& C=-I,
\end{cases}
\]
for all $B,C\in\SL{q}$.
In particular, $K(B,-B)=E(B,-B)=0$.
These definitions give $T=K+E$ and hence
$T+T^*=K+K^*+E+E^*$.
It therefore suffices to bound the smallest eigenvalues of $K+K^*$ and $E+E^*$.

We first consider $K + K^*$.
Let $\lambda = \lambda_{\min}(K+K^*)$ and let $V$ be the corresponding eigenspace.
Observe that
\[K + K^* = \sum_{C\in\SL{q}}k(C)(R_C + R_{C^{-1}}),\]
i.e.~$K + K^*$ is a linear combination of right translations.
Since any left translation and any right translation commute,
it follows that $K + K^*$ commutes with all left translations.
Consequently, we have
\[
(K+K^*)L_B f=L_B(K+K^*)f = \lambda L_B f,
\]
for all $f\in V$ and all $B \in \SL{q}$.
In particular, the linear space $V$ is invariant under $L_B$ and
so the function $\rho : \SL{q} \rightarrow \GL(V)$, defined by $\rho(B) f = L_B f$ for $f \in V$, is a representation of $\SL{q}$.

We distinguish two cases depending on whether the representation $\rho$ is trivial or not.
If $\rho$ is trivial, then since the only functions fixed by every left translation are constant, it must hold that $\one \in V$. However, each entry of $K+K^*$ is non-negative and so $(K+K^*)\one$ is non-negative,
which implies $\lambda\ge 0$.

We next analyze the case where $\rho$ is nontrivial.
\Cref{lem:dimension} implies that $\dim V\ge(q-1)/2$,
i.e.~ the multiplicity of the eigenvalue $\lambda$ in $K + K^*$ is at least $(q-1)/2$. Since the squared Frobenius norm of $K + K^*$ is the sum of the squares of its eigenvalues, we therefore have $
\|K+K^*\|_F^2 \geq \frac{q-1}{2}\lambda^2$. On the other hand, note that $|K(B,C)|=|k(B^{-1}C)| \leq q$ for every $B,C \in\SL{q}$, so every entry of the matrix $K+K^*$ has absolute value at most $2q$, and thus $\|K+K^*\|_F^2 \leq |\SL{q}|^2 (2q)^2
=\left(2q^2(q^2-1)\right)^2$. Putting these inequalities together, we obtain that
\[
|\lambda| \le 2q^2(q^2-1)\sqrt{\frac{2}{q-1}}
= 2\sqrt2\,q^2\sqrt{q^3+q^2-q-1}
\leq 2 \sqrt{2} \, q^2 \sqrt{5 q^3 / 4}
= \sqrt{10}\,q^{7/2},
\]
where the last inequality follows from the fact that $0\le \frac q4(q-2)^2=\frac{q^3}{4}-q^2+q$. We conclude that
\begin{equation}
\lambda_{\min}(K+K^*)\ge-\sqrt{10}\,q^{7/2}
\label{eq:K}
\end{equation}
regardless of whether the representation $\rho$ is trivial or nontrivial.

To complete the proof of the lemma,
it remains to bound $\lambda_{\min}(E + E^*)$.
We first obtain a bound on the Frobenius norm $\|E\|_F$. Using the definition of $E$, we compute that
\begin{align*}
\|E\|_F^2 
= \sum_{\substack{B\in\SL{q}\\C\in\SL{q}\setminus\{-I\}}}|E(B,BC)|^2
&= \sum_{\substack{B\in\SL{q}\\C\in\SL{q}\setminus\{-I\}}} \sum_{\substack{u\in P\\\chi_{u,C} \ne \one}}\overline{\chi_{u,C}(Bu)} \sum_{\substack{v \in P\\\chi_{v,C} \ne \one}}\chi_{v,C}(Bv)\\
&= \sum_{C \in \SL{q}\setminus\{-I\}} \sum_{\substack{u, v\in P\\\chi_{u,C}, \chi_{v,C} \ne \one}} \sum_{B \in \SL{q}} \overline{\chi_{u,C}(Bu)} \chi_{v,C}(Bv).
\end{align*}
We define the following shorthand notation: for $u,v \in P$ and $C \in \SL{q} \setminus \{-I\}$, let
\[m(u,v,C) = \sum_{B \in \SL{q}} \overline{\chi_{u,C}(Bu)} \chi_{v,C}(Bv).\]
Using this notation, we obtain that the squared Frobenius norm $\|E\|_F^2$ is equal to
\begin{equation}
\label{eq:second-moment}
\|E\|_F^2 = \sum_{C \in \SL{q}\setminus\{-I\}}
            \left(
	    \sum_{\substack{u \in P\\\chi_{u,C}\ne\one}}m(u,u,C)
	    +
	    \sum_{\substack{u,v\in P,\, u \neq v \\ \chi_{u,C},\chi_{v,C}\ne\one}}m(u,v,C) 
	    \right).
\end{equation}
We bound the two sums in \eqref{eq:second-moment} separately.

We start with the first sum, which is easier to bound.
The following holds for all $u\in P$ and $C\in \SL{q}\setminus\{-I\}$:
\[
|m(u,u,C)| = \sum_{B \in \SL{q}}|\chi_{u,C}(Bu)|^2 = |\SL{q}| \leq q^3,
\]
which implies that
\begin{equation} \label{eq:dependent}
\left|\sum_{\substack{u \in P\\\chi_{u,C}\ne\one}}m(u,u,C) \right| \leq q^4.
\end{equation}

We now analyze the second sum in \eqref{eq:second-moment}.
Fix $C \in \SL{q}\setminus\{-I\}$ and
$u, v \in P$ such that $u \neq v$ and $\chi_{u,C},\chi_{v,C}\ne\one$.
Since $u$ and $v$ are linearly independent,
the pairs $(Bu,Bv)$ for $B\in\SL{q}$ range exactly once over each pair $(w,y) \in \F_q^2 \times \F_q^2$ such that 
$\det \begin{psmallmatrix} \shortbar & \shortbar \\ w & y \\ \shortbar & \shortbar \end{psmallmatrix}=
 \det \begin{psmallmatrix} \shortbar & \shortbar \\ u & v \\ \shortbar & \shortbar \end{psmallmatrix}$.
For every $w\in\F_q^2 \setminus \{0\}$, fix any $y_w\in \F_q^2$ such that
$\det\begin{psmallmatrix} \shortbar & \shortbar \\ w & y_w \\ \shortbar & \shortbar \end{psmallmatrix}=
 \det \begin{psmallmatrix} \shortbar & \shortbar \\ u & v \\ \shortbar & \shortbar \end{psmallmatrix}$, and
observe that the set of $y\in\F_q^2$ satisfying
$\det \begin{psmallmatrix} \shortbar & \shortbar \\ w & y \\ \shortbar & \shortbar \end{psmallmatrix}=
 \det \begin{psmallmatrix} \shortbar & \shortbar \\ u & v \\ \shortbar & \shortbar \end{psmallmatrix}$
forms the affine line $\{y_w+tw:t\in\F_q\}$.
It follows that
\[
m(u,v,C) = \sum_{w \in \F_q^2 \setminus \{0\}} \sum_{t \in \F_q} \overline{\chi_{u,C}(w)} \chi_{v,C}(y_w + t w)
= \sum_{w \in \F_q^2 \setminus \{0\}} \overline{\chi_{u,C}(w)} \chi_{v,C}(y_w) \sum_{t \in \F_q} \chi_{v,C}(t w).
\]
For $w\in \F_q^2$, we define the function $\psi_w : \F_q \rightarrow S^1$ as $\psi_w(t) = \chi_{v,C}(tw)$ and
observe that $\psi_w$ is a character of $\F_q$.
In particular, it holds that
\[\sum_{t \in \F_q} \chi_{v,C}(t w) = \sum_{t \in \F_q} \psi_w(t) = 0\]
unless $\psi_w$ is the trivial character, in which case the sum equals $q$.
It follows that
\[
|m(u,v,C)| = \left| \sum_{\substack{w \in \F_q^2 \setminus \{0\}\\ \psi_w = \one}} \overline{\chi_{u,C}(w)} \chi_{v,C}(y_w) \sum_{t \in \F_q} \psi_{w}(t) \right|
\leq q \cdot |\{w \in \F_q^2 \setminus \{0\} : \psi_w = \one\}|.
\]
Observe that the function $w\mapsto\chi_{v,C}(tw)$ is a character of $\F_q^2$ for every $t\in\F_q$, and
since $\chi_{v,C}$ is a nontrivial character, the character $w\mapsto\chi_{v,C}(tw)$ is nontrivial for every $t\ne 0$.
Using $\chi_{v,C}(tw)=\psi_w(t)$, we obtain the following:
\[q^2 = \sum_{w \in \F_q^2} \psi_w(0)
  = \sum_{t \in \F_q} \sum_{w \in \F_q^2} \psi_w(t) 
  = \sum_{w \in \F_q^2} \sum_{t \in \F_q}  \psi_w(t) 
  = q + q \cdot |\{w \in \F_q^2 \setminus \{0\} : \psi_w = \one\}|.
  \]
We conclude that
\begin{equation}
\label{eq:muvC}
|m(u,v,C)| \leq q \cdot |\{w \in \F_q^2 \setminus \{0\} : \psi_w = \one\}|= q(q-1)\le q^2
\end{equation}
for all $C \in \SL{q}\setminus\{-I\}$ and $u, v \in P$ such that $u \neq v$ and $\chi_{u,C},\chi_{v,C}\ne\one$.

We obtain using $|P|=q$ and \eqref{eq:muvC} that
\begin{equation} \label{eq:independent}
\left|\sum_{\substack{u,v\in P,\, u \neq v \\ \chi_{u,C},\chi_{v,C}\ne\one}}m(u,v,C) \right| \leq q^4.
\end{equation}
We next combine \eqref{eq:second-moment}, \eqref{eq:dependent} and \eqref{eq:independent}
to obtain that
\[
\|E\|_F^2
\le (|\SL{q}| - 1)(q^4 + q^4)
\le2q^7,
\]
which yields that
\begin{equation}\label{eq:E}
\lambda_{\min}(E+E^*)
\ge-\|E+E^*\|_F
\ge-\bigl(\|E\|_F+\|E^*\|_F\bigr)
=-2\|E\|_F
\ge-2\sqrt2\,q^{7/2}.
\end{equation}
Finally, we put together \eqref{eq:K} and \eqref{eq:E} to obtain the desired bound
\[
\lambda_{\min}(T + T^*)
\ge\lambda_{\min}(K+K^*)+\lambda_{\min}(E+E^*)
\ge-(\sqrt{10}+2\sqrt2)q^{7/2}
\ge-6q^{7/2}. \qedhere
\]
\end{proof}

We are now ready to prove \Cref{thm:degree}.

\begin{proof}[Proof of \Cref{thm:degree}]
Let $q$ be an odd prime power.
Further, let $G$ be the group and $S\subseteq G$ as defined at the beginning of this section.
By \Cref{lem:minimal-generating},
the set $S$ is a minimal generating set and so the graph $\Gamma=\Cay(G,S)$ is minimal.
\Cref{lem:no-involutions} implies that the graph $\Cay(G,S)$ is $d$-regular where
\[
d=2|S|=2q(q(q^2-1)-1)=(2+o(1))q^4,
\]
and \Cref{lem:lambda-min} yields that
\[
\lambda_{\min} \ge -6q^{7/2}
=-\left(\frac6{2^{7/8}}+o(1)\right)d^{7/8}
> -4d^{7/8}
\]
when $q$ is sufficiently large.
Hence, there are infinitely many choices of $q$ such that $\lambda_{\min}(A) > -4d^{7/8}$
where $A$ is the adjacency matrix of the $d$-regular graph $\Cay(G,S)$.
Since the value of $d$ is different for different values of $q$,
the statement of the theorem follows.
\end{proof}

\section{Minimal Cayley graphs with large girth}\label{sec:girth}

In this section, we prove our main result,~\Cref{thm:main}.
The argument combines the construction presented in the previous section with an auxiliary Ramanujan Cayley graph.
The next lemma describes the way that the two graphs are combined while preserving desired spectral properties and boosting the girth.

\begin{lemma}
\label{prop:lift}
Let $G$ be a finite group,
let $S=\{s_1,\ldots,s_d\} \subseteq G \backslash \{1_G\}$ be a minimal generating set of $G$ that contains no involutions, and
let $A$ be the adjacency matrix of $\Cay(G,S)$.
Also, let $Q$ be another finite group,
let $T\subseteq Q\backslash\{1_Q\}$ be a generating set such that $|T|\ge d$ and $T\cap T^{-1}=\emptyset$, and
let $A_Q$ be the adjacency matrix of $\Cay(Q,T)$.
Finally, let $m$ be any positive integer.

Suppose that every eigenvalue of $A_Q$ different from $\lambda_1(A_Q)=2|T|$ has absolute value at most $\theta$ and
that every nontrivial representation of $Q$ has dimension at least $D_0>0$.
Choose any distinct $t_1,\ldots,t_d\in T$ and define the group $\widetilde G$ and a set $\widetilde S\subseteq\widetilde G$ as
\[
\widetilde G=G\times Q\quad\mbox{and}\quad
\widetilde S=\{(s_i,t_i):1\le i\le d\}.
\]

Then, the Cayley graph $\Cay(\widetilde G,\widetilde S)$ is $2d$-regular,
its girth is at least $\girth(\Cay(Q,T))$, and
its adjacency matrix $\widetilde A$ satisfies
\[
\lambda_{\min}(\widetilde A)\ge \min(\lambda_{\min}(A),-\mu),
\]
where 
\[
\mu=\left(\frac{|G|\bigl((2|T|)^{2m}+|Q|\theta^{2m}\bigr)}{D_0}\right)^{1/(2m)}.
\]
In addition, if $\mu<2d$, then $\widetilde S$ is a minimal generating set of $\widetilde G$.
\end{lemma}

\begin{proof}
We first analyze the structural properties of the Cayley graph $\Cay(\widetilde G,\widetilde S)$.
The graph $\Cay(\widetilde G,\widetilde S)$ is $2d$-regular,
since the size of $\widetilde{S}$ is $d$ and $\widetilde{S} \cap \widetilde{S}^{-1} = \emptyset$ as
$S\cap S^{-1}=\emptyset$ and $T \cap T^{-1} = \emptyset$.

We next bound the girth of $\Cay(\widetilde G,\widetilde S)$.
If this graph is acyclic, the claimed bound is immediate. Otherwise, let $(x_1, z_1), \ldots, (x_\ell, z_\ell)$ be a shortest cycle in $\Cay(\widetilde G,\widetilde S)$.
Observe that $z_1, \ldots, z_\ell,z_1$ is a closed walk in $\Cay(Q,T)$.
We first show that $z_i\not=z_{i+2}$ for every $1 \leq i \leq \ell$ (indices modulo $\ell$).
Assume that $z_i=z_{i+2}$,
i.e.~$z_{i+1}=z_it_j^{\varepsilon}$ and $z_{i+2}=z_i t_j^{\varepsilon} t_k^{\delta}$
for some $1 \leq j,k \leq d$ and $\varepsilon, \delta \in \{\pm1\}$.
By assumption $z_i=z_{i+2}$, we get $t_j^{\varepsilon} t_k^{\delta} = 1_Q$,
which implies that $j = k$ and $\varepsilon = - \delta$ as $T \cap T^{-1} = \emptyset$.
Consequently, we have
\[(x_{i+2},z_{i+2})=(x_i,z_i)(s_j, t_j)^{\varepsilon} (s_k, t_k)^{\delta}=(x_i,z_i)(s_j, t_j)^{\varepsilon}(s_j, t_j)^{-\varepsilon}=(x_i,z_i),\]
which is impossible since $(x_1, z_1), \ldots, (x_\ell, z_\ell)$ is a cycle in $\Cay(\widetilde G,\widetilde S)$.
We have shown that $z_i\not=z_{i+2}$ for every $1 \leq i \leq \ell$.
Hence, the shortest nonempty closed segment of the walk $z_1, \ldots, z_\ell, z_1$ is a cycle in $\Cay(Q,T)$ and
so $\girth({\Cay(\widetilde G,\widetilde S)})=\ell\ge\girth({\Cay(Q,T)})$.

We now analyze the spectral properties of the Cayley graph $\Cay(\widetilde G,\widetilde S)$.
Note that the rows and columns of the adjacency matrix $\widetilde A$ of $\Cay(\widetilde G,\widetilde S)$
correspond to the elements of the group $G\times Q$.
For a function $f\in\ell^2(G)$,
consider $F\in\ell^2(G\times Q)$ defined as $F(x,z)=f(x)$ for $(x,z)\in G\times Q$, and
observe that
\[
(\widetilde AF)(x,z)
=\sum_{i=1}^d\bigl(F(xs_i,zt_i)+F(xs_i^{-1},zt_i^{-1})\bigr)
=(Af)(x).
\]
It follows that the subspace $\Fc$ consisting of $F\in\ell^2(G\times Q)$ that are constant in the second coordinate
is invariant under $\widetilde A$ and
the eigenvalues of the linear map $\widetilde A$ restricted to $\Fc$ are precisely the eigenvalues of $A$.
We will refer to these eigenvalues of $\widetilde A$ as the \emph{old eigenvalues}.
Since $\widetilde A$ is self-adjoint, the orthogonal complement of $\Fc$ given by
\begin{equation}\label{eq:new-space}
\Fc^\perp = \left\{F\in\ell^2(G\times Q):\sum_{z\in Q}F(x,z)=0\text{ for every }x\in G\right\}
\end{equation}
is also invariant under $\widetilde{A}$.
We will refer to the eigenvalues of $\widetilde A$ restricted to $\Fc^\perp$ as the \emph{new eigenvalues}.
Note that every eigenvalue of $\widetilde A$ is either old or new and
every old eigenvalue $\lambda$ of $\widetilde A$ satisfies that $\lambda\ge\lambda_{\min}(A)$.

Let $\lambda$ be a new eigenvalue of $\widetilde A$ and
let $V$ be its eigenspace in the restriction of $\widetilde A$ to $\Fc^\perp$.
Left translations $L_{(1_G,t)}$, $t\in Q$, preserve $\Fc^\perp$ by \eqref{eq:new-space}.
Since left and right translations commute,
we have
\[
\widetilde A L_{(1_G,t)}F
=L_{(1_G,t)}\widetilde AF
=\lambda L_{(1_G,t)}F
\]
for every $t\in Q$ and every $F\in V$.
In particular, the space $V$ is invariant under left translations $L_{(1_G,t)}$, $t\in Q$.
Consider a map $\rho:Q\to\GL(V)$ defined as $\rho(t)=L_{(1_G,t)}|_V$,
which is a representation of $Q$.
If $\rho$ were a trivial representation,
then for every $(x,z)\in G\times Q$ and $F\in V$ we would have
\[
|Q|F(x,z)
= \sum_{t\in Q}(L_{(1_G, t)}F)(x,z)
= \sum_{t\in Q}F(x,t^{-1}z)
= \sum_{t'\in Q}F(x,t')=0,
\]
where the first equality follows as $\rho(t)=L_{(1_G,t)}|_V=I$ for every $t\in Q$ and
the last equality holds as $F\in\Fc^\perp$;
this is, however, impossible since $V$ contains a nonzero vector $F$.
Hence, the representation $\rho$ is nontrivial and so $\dim V\ge D_0$.
In particular, the multiplicity of $\lambda$ in the spectrum of $\widetilde A$ is at least $D_0$.

Note that $\widetilde{A}^{2m}((x,z),(x,z))$ is the number of closed walks of length $2m$
starting and ending at $(x,z)$ in the graph $\Cay(\widetilde G, \widetilde S)$.
Moreover, the projection of any such closed walk on the second coordinate
is a closed walk of length $2m$ starting and ending at $z$ in the graph $\Cay(Q,T)$.
Since the $t_i$ are distinct and $T\cap T^{-1}=\emptyset$, each step of the projected walk determines the corresponding generator $(s_i,t_i)$ or its inverse uniquely.
Thus the projection is injective on walks with a fixed starting vertex $(x,z)$, and
$\widetilde{A}^{2m}((x,z),(x,z))\leq A_Q^{2m}(z,z)$.
Hence, we obtain 
\begin{equation}
\label{eq:trace}
\begin{aligned}
D_0|\lambda|^{2m}
\le\tr(\widetilde A^{2m})
=\sum_{x\in G}\sum_{z\in Q}\widetilde A^{2m}((x,z),(x,z))
&\le |G|\sum_{z\in Q}A_Q^{2m}(z,z)\\
&=|G|\tr(A_Q^{2m})\\
&\le |G|\bigl((2|T|)^{2m}+|Q|\theta^{2m}\bigr),
\end{aligned}
\end{equation}
where the first inequality follows from the multiplicity of $\lambda$ and 
the last inequality follows from the fact that each of the $|Q|-1$ eigenvalues of $A_Q$ different from $2|T|$ has absolute value at most $\theta$.
It follows that $|\lambda|\le\mu$ for every new eigenvalue, in particular $\lambda\ge-\mu$,
where $\mu$ is defined as in the statement of the lemma.

It remains to prove the ``in addition'' part of the statement of the lemma.
Suppose that $\mu<2d$. 
Since $S$ is a generating set of $G$, $2d$ has multiplicity one among the old eigenvalues.
The assumption $\mu<2d$ implies that every new eigenvalue has absolute value less than $2d$, in particular, it is not equal to $2d$.
Consequently, the multiplicity of $2d$ among the eigenvalues of $\widetilde A$ is one and
so the graph $\Cay(\widetilde G,\widetilde S)$ is connected,
i.e.~ the set $\widetilde S$ is a generating set.
We now show that $\widetilde S$ is a minimal generating set.
Consider $(s_i,t_i) \in \widetilde S$ for some $1 \leq i \leq d$ and
observe that $\langle\widetilde S\setminus\{(s_i,t_i)\}\rangle\subseteq\langle S\setminus\{s_i\}\rangle\times Q$.
Since $\langle S\setminus\{s_i\} \rangle$ is a proper subgroup of $G$ (as $S$ is a minimal generating set),
we obtain that $\langle\widetilde S\setminus\{(s_i,t_i)\}\rangle\neq\widetilde G$.
Hence, $\widetilde S$ is a minimal generating set.
\end{proof}

A suitable Cayley graph $\Cay(Q,T)$ for the application of Lemma~\ref{prop:lift} and its properties
follow from Morgenstern's construction~\cite[Theorem 4.13(a)]{Mor94};
we include the construction and its analysis for completeness.

\begin{theorem}[Morgenstern]\label{thm:morgenstern}
Let $p$ be an odd prime power, let $h\ge2$ be even, and set $r=p^h$.
The group $\PSL{r}$ has a generating set $T\subseteq\PSL{r}$ that does not contain the identity such that
\[
|T|=\frac{p+1}{2}\quad\mbox{and}\quad T\cap T^{-1}=\emptyset.
\]
Every eigenvalue of the adjacency matrix of $\Cay(\PSL{r},T)$ different from $p+1$
has absolute value at most $2\sqrt p$.
In addition,
\[
\girth(\Cay(\PSL{r},T)) > 2h.
\]
\end{theorem}

\begin{proof}
Fix a generator $\zeta$ of the multiplicative group $\F_r \setminus \{0\}$ (recall that this group is cyclic) and
let $\xi=\zeta^2$.
We claim that the minimal polynomial $g$ of $\xi$ over $\F_p$ has degree $h$.
Indeed, let $\F_p(\xi)$ be the smallest subfield of $\F_r$ that contains both $\F_p$ and $\xi$, and
note that the degree of $g$ is $\log_p |\F_p(\xi)|$.
Moreover, since $\F_p(\xi) \subseteq \F_r$,
the subfield criterion for finite fields implies that $\log_p |\F_p(\xi)|$ must divide $\log_p |\F_r| = h$.
However, the multiplicative order of $\xi$ in $\F_r \setminus \{0\}$ is $(p^h-1)/2$ and
so $\log_p |\F_p(\xi)| \geq \log_p((p^h-1)/2) > h/2$;
since $\log_p |\F_p(\xi)|$ divides $h$, we conclude that $\log_p |\F_p(\xi)| = h$.

Since $g$ is an irreducible polynomial of degree $h$,
the map $\phi : \F_p[x]/g(x)\F_p[x] \rightarrow \F_r$ defined by $\phi(f+g(x)\F_p[x]) = f(\xi)$ for $f\in\F_p[x]$
is a field isomorphism,
where $\F_p[x]$ denotes the ring of polynomials over $\F_p$.
In particular, we have that $\phi(x+g(x)\F_p[x]) = \xi=\zeta^2$,
so the residue class of $x$ is a square in $\F_p[x]/g(x)\F_p[x]$.
Therefore, $g$ satisfies the polynomial hypotheses of~\cite[Theorem 4.13(a)]{Mor94}.

Since $h$ is even,
the subfield criterion for finite fields implies that $\F_{p^2}$ is a subfield of $\F_r$.
Choose a nonsquare $\nu\in\F_p$ and a root $\eta\in\F_{p^2}\subseteq\F_r$ of $z^2-\nu$.
Then $\eta^2=\nu$ and $\eta\notin\F_p$.
Set $U = \{ (\gamma, \delta) \in \F_p^2 : \delta^2 \nu - \gamma^2 = 1 \}$.
For any $(\gamma, \delta) \in U$, define the matrix $M_{\gamma,\delta}\in\SL{r}$ as
\[
M_{\gamma,\delta}=\zeta^{-1}\begin{pmatrix}1&\gamma-\delta\eta\\(\xi-1)(\gamma+\delta\eta)&1\end{pmatrix}.
\]
Next, observe that
\[
\det M_{\gamma,\delta}
=\zeta^{-2}\bigl(1-(\xi-1)(\gamma^2-\delta^2\nu)\bigr)
=\zeta^{-2}\xi=1,
\]
which implies that $M_{\gamma,\delta}\in\SL{r}$ and
its projective class $\{\pm M_{\gamma,\delta}\}$ belongs to $\PSL{r}$.
Set $\Pc = \{\{\pm M_{\gamma,\delta}\}: (\gamma,\delta) \in U\}$.
Since multiplying Morgenstern's matrices by $\zeta^{-1}$ gives determinant-one representatives of the same projective transformations,
Theorem 4.13(a) of \cite{Mor94} implies that $\Pc$ is an inverse-closed set of size $p+1$ that generates $\PSL{r}$,
and that $\Cay(\PSL{r},\Pc)$ is nonbipartite and Ramanujan.
Thus every eigenvalue of its adjacency matrix other than the simple eigenvalue $p+1$ has absolute value at most $2\sqrt p$.
The same theorem gives that its girth is larger than
\[ 
\frac23\log_p|\PSL{r}|+1
= \frac23 \log_p \left( \frac{r(r^2 - 1)}{2} \right) + 1
> 2h,
\]
where we have used that $(r^3-r)/2\ge r^3/3$ and $p\ge3$.

It remains to show that $\Pc = T \cup T^{-1}$ for some set $T$ satisfying $T \cap T^{-1} = \emptyset$ and $|T| = (p+1)/2$.
We show that inversion partitions $\Pc$ into pairs of distinct elements.
Choosing one element from each pair will then give the desired set $T$.
Consider $\{ \pm M_{\gamma,\delta} \} \in \Pc$.
Observe that $M_{\gamma,\delta}M_{-\gamma,-\delta}=I$ and so $\{\pm M_{\gamma,\delta} \}^{-1}= \{ \pm M_{-\gamma,-\delta} \}$.
If $\{ \pm M_{\gamma,\delta} \}^{-1} = \{\pm M_{\gamma,\delta} \}$,
then $M_{-\gamma, -\delta} = M_{\gamma,\delta}$ (as the diagonal entries of both $M_{\gamma,\delta}$ and $M_{-\gamma, -\delta}$ are $\zeta^{-1}$) and
so $-\gamma + \delta \eta = \gamma - \delta \eta$ and $-\gamma - \delta \eta = \gamma + \delta \eta$.
Since $\eta$ is not in $\F_p$ and the characteristic of $\F_p$ is odd,
$\{ \pm M_{\gamma,\delta} \}^{-1} = \{\pm M_{\gamma,\delta} \}$ would imply that $(\gamma, \delta) = (0,0)$,
which is impossible as $(0,0) \notin U$.
Thus inversion has no fixed points in $\Pc$; in particular, $\Pc$ does not contain the identity.
Choosing one element from each inverse pair gives $|T|=(p+1)/2$ and $T\cap T^{-1}=\emptyset$.
Since $\Pc=T\cup T^{-1}$, the set $T$ generates $\PSL{r}$ and defines the same Cayley graph as $\Pc$.
\end{proof}

We now combine \Cref{thm:degree}, \Cref{prop:lift} and \Cref{thm:morgenstern} to prove our main result.

\begin{proof}[Proof of \Cref{thm:main}]
Let $q$ be a power of three and
consider the group $G$ and its generating set $S$ as in \Cref{sec:base}.
Note that $d=|S|=q(q(q^2-1)-1)$ and $|G|=q^{2d}q(q^2-1)$.
By \Cref{lem:minimal-generating}, \Cref{lem:no-involutions} and \Cref{lem:lambda-min},
$S$ is a minimal generating set of $G$ that contains no involutions and
the adjacency matrix $A$ of $\Cay(G,S)$ satisfies $\lambda_{\min}(A)\ge-6q^{7/2}$.

We now apply \Cref{thm:morgenstern} with $p=3q^4$, $h=2\left\lceil \frac{5}{2} \log_p|G| \right\rceil$, and $r=p^h$
to obtain a generating set $T$ of $Q = \PSL{r}$ with $T \cap T^{-1} = \emptyset$ and $|T| = (p+1)/2 > d$.
Note that all eigenvalues of the adjacency matrix of $\Cay(Q, T)$ different from $2|T|$ have absolute value at most $2\sqrt{p}$ and
the girth of $\Cay(Q,T)$ is larger than $2h$.
\Cref{lem:dimension} implies that any nontrivial representation of $Q$ has dimension at least $D_0=(r-1)/2$.
We now apply \Cref{prop:lift} to the groups $G$ and $Q$ with their respective subsets $S\subseteq G$ and $T\subseteq Q$, taking $m=8d$, $\theta=2\sqrt p$ and $D_0$ as above.
It follows that the Cayley graph $\Cay(\widetilde G, \widetilde S)$ is $2d$-regular,
its girth is at least $\girth(\Cay(Q, T))$, and
its adjacency matrix $\widetilde A$ satisfies $\lambda_{\min}(\widetilde A) \geq \min \left(\lambda_{\min}(A), -\mu \right)$
where $\mu = \left( \frac{|G|}{D_0}\left( (2|T|)^{2m} + |Q| (2 \sqrt{p})^{2m} \right)\right)^{1/(2m)}$.

We next show that $\mu<2d$ so that
we can conclude that $\widetilde S$ is a minimal generating set of $\widetilde G$ by \Cref{prop:lift}.
First note that $|G|^5 \leq r \leq |G|^{5 + o(1)}$ and so $|Q| \leq |G|^{15+o(1)}$ and $D_0 \geq \frac{1}{2 + o(1)}|G|^5$.
Since $q^{2d} \leq |G| \leq q^{2d+3}$ and $d = (1-o(1))q^{4}$, we obtain
\begin{align*}
\mu 
\leq \left(\frac{|G|}{D_0}\right)^{1/(2m)} \left(2|T| + |Q|^{1/(2m)} 2\sqrt{p} \right)
&\leq \left(\frac{2 + o(1)}{|G|^{4}}\right)^{1/(16d)} \left( (p+1) + 2 \sqrt{p} |G|^{\frac{15+o(1)}{16 d}} \right)\\
&\leq \frac{1 + o(1)}{q^{1/2}} \left( (3+o(1))q^4 + 2 \sqrt{3} q^2 q^{(2d+3)\frac{15+o(1)}{16 d}} \right)\\
&= (3+o(1))q^{7/2}.
\end{align*}
Thus, if $q$ is sufficiently large, we have that $\mu < \min(2d,4q^{7/2})$.
We now conclude that $\widetilde S$ is a minimal generating set of $\widetilde G$ and
$\lambda_{\min}(\widetilde A)\ge \min \left(\lambda_{\min}(A), -\mu \right)\ge-6q^{7/2}$.

We now analyze the structural properties of the graph $\Cay(\widetilde G, \widetilde S)$,
i.e.~its independence number and its girth.
Set $n =|\widetilde G| = |G| |Q| = |G|^{16 + o(1)} = q^{(32 + o(1)) q^4}$ and
note that $\frac{\log \log n}{\log n} = \frac{1+o(1)}{8q^4}$.
Hoffman's bound, i.e.~\Cref{lem:ratio}, yields that
\begin{align*}
\frac{\alpha(\Cay(\widetilde G,\widetilde S))}{n}
\leq \frac{-\lambda_{\min}(\widetilde A)}{2d - \lambda_{\min}(\widetilde A)}
\le\frac{6q^{7/2}}{2d+6q^{7/2}}
&=(3+o(1))q^{-1/2}\\
&=\left(3\cdot8^{1/8}+o(1)\right)
\left(\frac{\log\log n}{\log n}\right)^{1/8}\\
&<4\left(\frac{\log\log n}{\log n}\right)^{1/8}
\end{align*}
when $q$ is sufficiently large.
This establishes the claimed bound on the independence number.
We finally bound the girth of the graph $\Cay(\widetilde G, \widetilde S)$ as
\begin{align*}
\girth(\Cay(\widetilde G,\widetilde S))
& \geq \girth(\Cay(Q,T))
  >2h
  = 2 \frac{\log r}{\log p}
  \geq 10 \frac{\log |G|}{\log p}\\
& \geq 10 \frac{2d \log{q}}{\log 3 + 4 \log{q}}
  = (5 - o(1))q^4
  = \frac{5 - o(1)}{8} \frac{\log n}{\log \log n}
  >\frac12\frac{\log n}{\log\log n}
\end{align*}
assuming that $q$ is sufficiently large.
Hence, the claimed bound on the girth also holds.
\end{proof}

\section{Concluding remarks}

To conclude, we briefly discuss spectral properties of minimal Cayley graphs,
particularly focusing on the bounds on $\lambda_2$ and $|\lambda_{\min}|$.
In the case of $\lambda_2$, we can provide a tight lower bound.

\begin{theorem}\label{pro:second-lower}
Let $G$ be a finite group and $S\subseteq G\setminus\{1_G\}$.
If $\Cay(G,S)$ is a $d$-regular minimal Cayley graph with $d>0$,
then the second largest eigenvalue of its adjacency matrix $A$ satisfies
\[
\lambda_2(A)\ge d-4.
\]
\end{theorem}

Before proving \Cref{pro:second-lower},
we give examples showing that the bound in \Cref{pro:second-lower} is tight for infinitely many $d$.
Consider the group $Q_8=\{\pm1,\pm i,\pm j,\pm k\}$ of quaternions, where $i^2=j^2=k^2=ijk=-1$.
Observe that the set $\{i,j\}$ is a minimal generating set and
the graph $\Cay(Q_8, \{i,j\})$ is a complete bipartite graph with parts $\{\pm1,\pm k\}$ and $\{\pm i,\pm j\}$.
In particular, the eigenvalues of $\Cay(Q_8, \{i,j\})$  are $-4$, $0$ and $4$ only.
For $r\in\N$, consider the group $G=Q_8^r$ and
the set \[S = \bigcup_{t=1}^{r}\{ g \in G : g_t \in \{i,j\}\text{ and } g_s = 1 \text{ for } s \neq t\}.\]
Observe that $S$ is a minimal generating set of the group $G$ and
the minimal Cayley graph $\Cay(G,S)$ is the Cartesian product of $r$ copies of $\Cay(Q_8,\{i,j\})$.
In particular, the graph $\Cay(G,S)$ is $d$-regular where $d=4r$ and
each of its eigenvalues is of the form $\mu_1 + \ldots + \mu_r$ where $\mu_i \in \{4, 0, -4\}$, $i \in [r]$.
In particular, the second largest eigenvalue of the adjacency matrix of $\Cay(G,S)$ is $d-4$.

\begin{proof}[Proof of \Cref{pro:second-lower}]
Fix a group $G$ and a minimal generating set $S\subseteq G$.
Note that $\Cay(G,S)$ is $d$-regular where $d=|S\cup S^{-1}|$ and that
the adjacency matrix of $\Cay(G,S)$ is $A=\sum_{t\in S\cup S^{-1}}R_t$.
Note that $\one$ is the eigenvector of $A$ corresponding to the eigenvalue $d$.
Let $s$ be any element of $S$;
set $H=\langle S\setminus\{s\}\rangle$ and $f=|G|\one_H-|H|\one\in\ell^2(G)$.
By the minimality of $S$, $H$ is a proper subgroup of $G$ and so $f$ is a nonzero vector.
Observe that $\langle\one,f\rangle=0$ and $R_tf=f$ for every $t\in(S\cup S^{-1})\setminus\{s,s^{-1}\}$.
Since $f$ is real-valued and $R_t$ is a permutation matrix, $\langle f,R_tf\rangle$ is real.
Cauchy--Schwarz and $\|R_tf\|_2=\|f\|_2$ therefore give
$\langle f,R_tf\rangle\ge-\langle f,f\rangle$ for $t\in\{s,s^{-1}\}$.
Since $\one$ is the eigenvector corresponding to $d$ and $\langle\one,f\rangle=0$,
we obtain using the variational definition of $\lambda_2$ that
\[
\lambda_2 
\geq \frac{\langle f,Af\rangle}{\langle f, f \rangle}
= d - |\{s,s^{-1}\}| + \sum_{t\in\{s,s^{-1}\}}\frac{\langle f,R_tf\rangle}{\langle f, f \rangle}
\ge d-2|\{s,s^{-1}\}|
\ge d-4,
\]
as desired.
\end{proof}

Theorem~\ref{thm:degree}
raises the question of how small $|\lambda_{\min}(A)|$ can be for a minimal $d$-regular Cayley graph.
An Alon--Boppana-type argument, which we present as \Cref{prop:ramanujan-lower}, implies that
\[
|\lambda_{\min}(A)| \geq 2\sqrt{d-1} - O(d^{1/6}).
\]
On the other hand, the second eigenvalue $\lambda_2(A)$ must satisfy 
\[
\lambda_2(A) \geq d - 4.
\]
In particular, a minimal Cayley graph cannot be a Ramanujan graph when $d$ is large;
recall that a \emph{Ramanujan graph} is~a connected $d$-regular graph such that
the absolute value of every eigenvalue different from $d$ and $-d$ is at most $2\sqrt{d-1}$.
Nonetheless, inspired by the lower bound given in \Cref{prop:ramanujan-lower},
we introduce the following definition:
a $d$-regular minimal Cayley graph is a \emph{Ramanujan minimal Cayley graph}
if all of its eigenvalues are at least $-2\sqrt{d-1}$.
This leads to the following questions:

\begin{question}\label{ques:ramanujan}
Do there exist Ramanujan minimal Cayley graphs with arbitrarily large degree?
\end{question}

\begin{question}\label{ques:ramanujan-girth}
Do there exist Ramanujan minimal Cayley graphs with arbitrarily large degree and girth?
\end{question}

We now prove the announced lower bound on $|\lambda_{\min}(A)|$;
the argument is analogous to that used to prove the Alon--Boppana bound.
Note that \Cref{prop:ramanujan-lower} implies (use $r=\lfloor d^{1/6}\rfloor$) that
$\lambda_{\min}(A)\le -2\sqrt{d-1} + O(d^{1/6})$ for the adjacency matrix $A$ of a $d$-regular minimal Cayley graph.

\begin{theorem}\label{prop:ramanujan-lower}
Let $G$ be a finite group and $S\subseteq G\setminus\{1_G\}$.
Suppose that $\Cay(G,S)$ is a $d$-regular minimal Cayley graph with $d>0$, and
let $\lambda_{\min}$ be the smallest eigenvalue of its adjacency matrix.
For every integer $1\le r<d/2$, we have
\[
|\lambda_{\min}| \ge
2\sqrt{d-2r}\cos\left(\frac{\pi}{r+2}\right) - 2r.
\]
\end{theorem}

\begin{proof}
Let $V_0=\{1_G\}$ and, for $k\in [r]$, let
\[
V_k=\{s_1^{\varepsilon_1}\cdots s_k^{\varepsilon_k}:s_i\in S,\ \varepsilon_i\in\{\pm1\},\ s_i\ne s_j\text{ for all }i\ne j\}.
\]
Note that $d=|S\cup S^{-1}|\le2|S|$; as $r<d/2$, each set $V_k$, $k\in [r]$, is nonempty.
We now argue that the sets $V_0,\ldots,V_r$ are pairwise disjoint.
First observe that any word in the elements of $S$ and their inverses that is equal to the identity $1_G$
cannot have a single occurrence of an element of $S$ (counting both the element and its inverse together):
indeed, if the word contained an element $s$ of $S$ once,
then $s$ can be expressed in terms of the remaining elements of $S$,
which would contradict the minimality of $S$.
In particular, $1_G\notin V_k$ for $1\le k\le r$.
Assume now that $s_1^{\varepsilon_1}\cdots s_k^{\varepsilon_k} \in V_k$ and
$t_1^{\delta_1}\cdots t_\ell^{\delta_\ell} \in V_{\ell}$ are equal for $k\ne\ell$.
It follows that $t_\ell^{-\delta_\ell}\cdots t_1^{-\delta_1}s_1^{\varepsilon_1}\cdots s_k^{\varepsilon_k} = 1_G$ and so
$\{s_1,\ldots,s_k\}=\{t_1,\ldots,t_\ell\}$ (otherwise one of the elements occurs exactly once in this word, which is impossible).
However, this implies that $k=\ell$ contrary to our assumption $k\ne\ell$.

Consider a vertex $x\in V_k$, $0\le k\le r$, and
a neighbor $y\in V_{\ell}$ of $x$, i.e.~$y=xu^\eta$ for some $u\in S$ and $\eta\in\{\pm1\}$.
We write $x$ as $s_1^{\varepsilon_1}\cdots s_k^{\varepsilon_k}$ and $y$ as $t_1^{\delta_1}\cdots t_\ell^{\delta_\ell}\in V_\ell$, and
obtain that $t_\ell^{-\delta_\ell}\cdots t_1^{-\delta_1}s_1^{\varepsilon_1}\cdots s_k^{\varepsilon_k}u^\eta = 1_G$,
which implies that $\{s_1,\ldots,s_k\}\setminus\{u\} =\{t_1,\ldots,t_\ell\}\setminus\{u\}$ and so $|k-\ell|\le1$.
Moreover, if $k=\ell$, then it holds that $u \in \{s_1,\ldots,s_k\}$;
in particular, any $x\in V_k$ has at most $2k$ neighbors in $V_k$.

For $0\le k<r$, let $e(V_k,V_{k+1})$ be the number of edges between $V_k$ and $V_{k+1}$.
For $0\le k\le r$, let $e(V_k)$ be the number of edges with both endpoints in $V_k$; in particular, $e(V_0)=0$.
Fix $0\le k<r$ and $x=s_1^{\varepsilon_1}\cdots s_k^{\varepsilon_k}\in V_k$.
Every neighbor of $x$ of the form $xu^\eta$ for $u\in S\setminus\{s_1,\ldots,s_k\}$ and $\eta\in\{\pm1\}$
belongs to $V_{k+1}$ by its definition.
Hence, $x$ has at least
\[
\left|\{u^\eta:u\in S\setminus\{s_1,\ldots,s_k\},\ \eta \in \{\pm1\}\}\right|
\ge |S\cup S^{-1}|-\left|\{s_i^\eta:1\le i\le k, \eta \in \{\pm 1\}\}\right|
\ge d-2k
\]
distinct neighbors in $V_{k+1}$. 
Since every vertex in $V_{k+1}$ has at least one neighbor in $V_k$, we obtain that
\[
e(V_k, V_{k+1}) \ge \max\left( (d-2k)|V_k|,|V_{k+1}| \right)
\ge\sqrt{(d-2k)|V_k||V_{k+1}|}.
\]

For $0\le k\le r$, let $a_k=\sin\frac{(k+1)\pi}{r+2}>0$ and define $f \in \ell^2(G)$ by
\[
f_x=\sum_{k=0}^r\frac{(-1)^ka_k}{\sqrt{|V_k|}}\left(\one_{V_k}\right)_x.
\]
Since the sets $V_k$ are pairwise disjoint,
it holds that $\langle f,f\rangle=\sum_{k=0}^r a_k^2 > 0$.
Moreover, the sine addition formula implies that
\[
\sum_{k=0}^{r-1}a_ka_{k+1}=\cos\left(\frac{\pi}{r+2}\right) \sum_{k=0}^r a_k^2.
\]
It follows that the following holds for $\langle f,Af\rangle$ where $A$ is the adjacency matrix of $\Cay(G,S)$:
\begin{align*}
\langle f,Af\rangle
&=\sum_{k=0}^r\frac{a_k^2}{|V_k|}2e(V_k)
-2\sum_{k=0}^{r-1}\frac{a_ka_{k+1}}{\sqrt{|V_k||V_{k+1}|}} e(V_k, V_{k+1})\\
&\le2r\sum_{k=0}^r a_k^2-2\sqrt{d-2r}\sum_{k=0}^{r-1}a_ka_{k+1}\\
&=\left(2r-2\sqrt{d-2r}\cos\left(\frac{\pi}{r+2}\right)\right)\langle f,f\rangle.
\end{align*}
The variational definition of $\lambda_{\min}(A)$ implies 
\[
\lambda_{\min}(A)
\le \frac{\langle f,Af\rangle}{\langle f,f\rangle}
\le -2\sqrt{d-2r}\cos\left(\frac{\pi}{r+2}\right) + 2r.
\]
Since $d>0$, the adjacency matrix is nonzero and has trace zero, so $\lambda_{\min}(A)<0$.
Thus $|\lambda_{\min}(A)|=-\lambda_{\min}(A)$, which proves the asserted bound.
\end{proof}

We now turn our attention to the structural properties of minimal Cayley graphs.
\Cref{thm:main} gives examples of $n$-vertex minimal Cayley graphs $\Gamma$ (for infinitely many values of $n$) such that
\[
\frac{\alpha(\Gamma)}n\le O\left(\left(\frac{\log\log n}{\log n}\right)^{1/8}\right).
\]
Consider next an $n$-vertex $d$-regular minimal Cayley graph $\Gamma=\Cay(G,S)$
where $S=\{s_1,\ldots,s_{\ell}\}$ and note that
each group $G_{i-1}$ is a proper subgroup of $G_i$ for all $1 \leq i \leq \ell$
where $G_0=\{1_G\}$ and $G_i=\langle\{s_1,\ldots,s_i\}\rangle$ for $1\le i\le\ell$.
Indeed, equality $G_{i-1}=G_i$ would make $s_i$ redundant in $S$.
Consequently, $|G_i|\ge2|G_{i-1}|$.
It follows that $2^{|S|} \leq |G_{|S|}| \le n$ and so $d \leq 2|S| \leq 2 \log n$.
Next observe that the neighborhood of any vertex $v \in V(\Gamma)$ induces a matching and isolated vertices in $\Gamma$:
indeed, if two neighbors of $v$ are adjacent, then they are $vs$ and $vs^{-1}$ (otherwise, we obtain a contradiction
with the minimality of $S$ similarly to the proof of \Cref{prop:ramanujan-lower}) and so $s^3 = 1_G$.
In particular, the only edges in the neighborhood of $v$ correspond to a matching with at most one edge per element of $S$.
Thus every neighborhood spans at most $d/2$ edges.
Applying Hurley and Pirot's coloring bound~\cite[Corollary 1]{HurP21} gives
$\chi(\Gamma)=O(d/\log d)$ as $d\to\infty$.
Together with the elementary bound $\chi(\Gamma)\le d+1$ for bounded $d$, this yields
\[
\frac{\alpha(\Gamma)}n
\ge\frac1{\chi(\Gamma)}
\ge\Omega\left(\frac{\log(d+1)}{d+1}\right)
\ge\Omega\left(\frac{\log\log n}{\log n}\right),
\]
where the last inequality uses $d\le2\log n$ and holds as $n\to\infty$.
Hence, there is a substantial gap between the upper bound given by \Cref{thm:main} and
the preceding lower bound, which leads to the following problem.

\begin{question}
\label{ques:independence}
How small can the independence ratio of an $n$-vertex minimal Cayley graph be?
\end{question}

Garc\'ia-Marco and Knauer \cite{GarK25} showed that
the graph $\Cay(G,S)$ is $3$-colorable for any minimal generating set $S$
whenever the group $G$ is nilpotent, Dedekind, or generalized dihedral.
This motivates the following general question.

\begin{question}
Which group-theoretic properties $\mathcal{P}$ guarantee the existence of a constant $K$ such that
the Cayley graph $\Cay(G,S)$ is $K$-colorable for every finite group $G$ with property $\mathcal{P}$ and
every minimal generating set $S$ of $G$?
\end{question}

\section*{AI declaration}

We produced the original construction of minimal Cayley graphs with vanishing independence ratio and large girth
using ChatGPT-6 Astra in September 2026;
this construction was based on the semidirect product arising from the action of $\GL(\F_2^r)$ on $\F_2^r$ and it produced a significantly weaker bound on the independence ratio.
We then streamlined the produced construction to the one presented in the paper,
which is based on the action of $\SL{q}$ on $\F_q^2$ and which we find more accessible.
We also used ChatGPT-6 Astra in this step of our work, as well as
to improve the grammar and formatting of the manuscript.
We have reviewed and verified the content of the final manuscript and
take full responsibility for it.

\bibliographystyle{bibstyle}
\bibliography{cayley}
\end{document}